\documentclass[preprint,12pt]{elsarticle}

\usepackage{amsmath}
\usepackage{amssymb}
\usepackage{amsthm}
\usepackage{dsfont}

\usepackage{graphicx}
\usepackage{float}
\usepackage{subcaption} 

\usepackage{xcolor}
\definecolor{revisionred}{RGB}{178,34,34}

\usepackage[colorinlistoftodos]{todonotes}

\usepackage[colorlinks=true,allcolors=blue]{hyperref}

\theoremstyle{plain}
\newtheorem{theorem}{Theorem}[section]
\newtheorem{lemma}{Lemma}[section]

\newtheorem{remark}[theorem]{Remark}

\numberwithin{equation}{section}
\numberwithin{lemma}{section}

\journal{Inverse Problems}

\usepackage{hyperref}
\usepackage{caption}
\usepackage{bm}
\usepackage{booktabs}
\usepackage{setspace}

\newcounter{algorithm}

\begin{document}
\begin{frontmatter}

\title{Equivalent-Medium Approach to Inverse Obstacle Scattering with a Single Incident Wave\tnoteref{label1}}
\tnotetext[label1]{This research was funded by NSFC grant number 11801218.}

\author[jnu]{Siya Wang}
\author[jnu]{Juan Liu\corref{a}}
\cortext[a]{Corresponding author. Email: liujuan@jnu.edu.cn}

\affiliation[jnu]{organization={Department of Mathematics, Jinan University},
            city={Guangzhou},
            state={Guangdong},
            postcode={510632}, 
            country={China}}

\begin{abstract}
This paper presents a novel equivalent-medium approach for locating multiple disjoint obstacles in two-dimensional acoustic scattering from far-field data generated by a single incident wave. The approach replaces the unknown obstacles with a penetrable medium that produces the same far-field pattern, thereby reformulating the inverse obstacle scattering problem as an inverse medium problem on a fixed computational domain. Under suitable assumptions, we establish the existence of equivalent media whose contrasts are supported within the union of the obstacles and prove that the filled-in support of an equivalent contrast must intersect the closure of each individual obstacle. For numerical implementation, we employ a physics-informed neural network enhanced with Fourier features to reconstruct an equivalent medium. The spatial distribution of the recovered contrast is then used to infer obstacle locations and obtain preliminary shape information. Numerical experiments demonstrate the effectiveness of the proposed approach in identifying single and multiple obstacles without prior knowledge of their number or boundary conditions, including cases with noisy and limited-aperture far-field data.
\end{abstract}

\begin{keyword}
inverse obstacle scattering, multiple obstacles,
single incident wave, equivalent-medium approach,
physics-informed neural network
\MSC 78A46 \sep 35R30 \sep 65N21 

\end{keyword}

\end{frontmatter}



\section{Introduction}

Inverse scattering problems for time-harmonic acoustic waves arise in applications such as ultrasound imaging, sonar detection, and nondestructive testing. The objective is to determine the location, geometry, or physical properties of unknown scatterers from measurements of the scattered field~\cite{colton2019inverse}. In this paper, we consider the reconstruction of a collection of disjoint obstacles in two dimensions from far-field data generated by a single incident wave at a fixed wavenumber. Neither the number of obstacles nor the boundary condition imposed on each obstacle is assumed to be known a priori.

Iterative and sampling methods are two major approaches to inverse scattering~\cite{colton2018looking}. Iterative methods, such as Newton-type and level-set methods, can yield accurate reconstructions but may require prior knowledge of boundary conditions and can be sensitive to initialization~\cite{kress2003newton,dorn2006level}. Classical sampling methods, including the linear sampling and factorization methods, typically rely on far-field measurements corresponding to multiple incident directions~\cite{colton1996simple,kirsch2008factorization}.

Several approaches have been developed to extract geometric information from a single far-field pattern. Orthogonality and direct sampling methods provide computationally efficient indicators for imaging scatterers~\cite{potthast2010study,li2013direct}. Rational approximation methods have also been developed to estimate the number and locations of well-separated scatterers~\cite{hanke2012one,griesmaier2025one}. Other approaches, including the range test, the extended sampling method, and enclosure methods, provide information about the location or geometric support of unknown obstacles under various assumptions~\cite{potthast2003range,liu2018extended, liu2019extended, liu2026extended, ikehata2011inverse}. Despite these developments, locating an unknown number of disjoint obstacles from far-field data for a single incident wave remain challenging, particularly when their boundary conditions are not known a priori and the observation aperture is limited.

Deep learning has also been increasingly applied to inverse scattering problems~\cite{chen2020review,rezio2026review}. Physics-informed neural networks (PINNs) can be optimized for individual inverse problems by combining governing equations with available measurements, without requiring precomputed paired training data or relying on generalization from a fixed training distribution~\cite{raissi2019physics}. These networks have been applied to electromagnetic inverse medium scattering, where both the wavefield and material coefficients can be represented on a fixed background domain~\cite{hu2023more,wu2026regularization}. In inverse obstacle scattering, however, the exterior domain and its boundary are unknown, making it more difficult to formulate physical constraints. While some physics-constrained approaches explicitly parameterize a single obstacle boundary and assume prescribed boundary conditions~\cite{yin2025physics,zheng2025shape}, extending these formulations to an unknown number of disjoint obstacles with unspecified boundary conditions remains challenging.

In this work, we address these challenges by developing an equivalent-medium approach to inverse obstacle scattering. The central idea is to replace the unknown obstacles with a penetrable medium that produces the same far-field pattern for a given incident wave, thereby reformulating the inverse obstacle scattering problem as an inverse medium problem on a fixed computational domain. We establish the existence of equivalent media with contrasts supported within the obstacle region and investigate the geometric relationship between the filled-in supports of these equivalent contrasts and the underlying obstacles. In particular, we demonstrate that the filled-in support of an equivalent contrast must intersect the closure of the overall obstacle region. Furthermore, under additional assumptions, we prove that it must intersect the closure of each individual connected component of the obstacles. These findings provide a rigorous theoretical foundation for utilizing the reconstructed contrast to identify individual scatterers.

The proposed approach is related to the inverse-source reformulations introduced in~\cite{hanke2012one,griesmaier2025one}, where obstacle scattering is represented via distributional sources and localization is achieved through rational approximation. Effective-medium models have also been derived for bubbly fluids near the Minnaert resonance through a continuum limit of many small bubbles~\cite{ammari2017effective}. More recently, an effective-medium approximation for embedded sound-soft obstacles in anisotropic inhomogeneous media was established, together with rigorous error estimates~\cite{diao2026effective}. Unlike such asymptotic effective-medium approximations, our approach establishes an exact far-field equivalence for a prescribed incident wave at a fixed wavenumber. Moreover, it requires no prior knowledge of the number or boundary conditions of the obstacles.

For the numerical implementation, we employ a Fourier-feature-enhanced physics-informed neural network to jointly reconstruct the scattered field and the equivalent refractive index. Specifically, Fourier feature mappings are incorporated to overcome the spectral bias and improve the network's capacity to represent high-frequency oscillatory and spatially localized wavefields. The loss function is comprehensively designed to enforce the governing equation, a Dirichlet-to-Neumann (DtN) boundary condition, far-field data consistency, and sparsity regularization. The magnitude of the recovered contrast is subsequently utilized as an indicator for obstacle localization. Numerical experiments show the effectiveness of the proposed approach in accurately localizing multiple obstacles, even in the absence of prior knowledge regarding their number or boundary conditions, and demonstrate its robustness against noisy and limited-aperture far-field data.

The remainder of this paper is organized as follows. Section~\ref{sec2} introduces the direct and inverse obstacle scattering problems. Section~\ref{sec3} establishes the theoretical foundations of the equivalent-medium approach, including the existence and geometric properties of equivalent media. Section~\ref{sec4} presents the PINN-based numerical implementation, including the network architecture and loss function. Section~\ref{sec5} presents numerical experiments to evaluate the proposed approach. Finally, Section~\ref{sec6} concludes the paper.

\section{Direct and Inverse Obstacle Scattering Problems}\label{sec2}

We consider the acoustic obstacle scattering problem in $\mathbb{R}^2$.
Let
\[
D=\bigcup_{j=1}^{N}D_j\subset \mathbb{R}^2
\]
be a bounded open set, where $D_j$, $j=1,\cdots,N$, are mutually disjoint
simply connected bounded domains with $C^2$ boundaries and
$\overline{D}_{j_1}\cap \overline{D}_{j_2}=\emptyset$ for $j_1\neq j_2$. The exterior
domain $\mathbb{R}^2\setminus\overline{D}$ is assumed to be connected. We denote by $u^{i}(x), x\in \mathbb{R}^2$ the incident wave. The scattering problem is to find the scattered field $u^s$ or the total field $u=u^i+u^s$ such that
\begin{equation}\label{direct1}
  \left\{
   \begin{array}{ll}
   &\Delta u+k^2 u=0,\ \ \ \textrm{in}\  \mathbb{R}^2\setminus \overline{D}, \\
   &\lim\limits_{{r}\rightarrow\infty}\sqrt{r}(\partial u^s/\partial r-\mathrm{i}ku^s)=0,
   \end{array}\right.
\end{equation}
where $k>0$ is the wavenumber, $r=|x|$, and $\mathrm{i}=\sqrt{-1}$ is the imaginary unit. The well-posedness of the direct scattering problem requires suitable boundary conditions on $\partial D$, depending on the physical properties of the obstacles. Since $D$ consists of multiple disjoint obstacles $D_j$ ($j=1,\ldots,N$), each obstacle may be subject to a different boundary condition. We therefore partition the index set $\{1,2,\ldots,N\}$ into three mutually disjoint subsets $\mathcal{I}_S$, $\mathcal{I}_H$, and $\mathcal{I}_I$, corresponding to sound-soft, sound-hard, and impedance obstacles, respectively, such that
\begin{equation*}
\{1,2,\cdots,N\}=\mathcal{I}_S\cup \mathcal{I}_H \cup \mathcal{I}_I.
\end{equation*}
Accordingly, the total field $u$ in \eqref{direct1} satisfies
\begin{itemize}
\item[1)] the Dirichlet boundary condition
\begin{equation*}
u=0, \ \ \ \textrm{on}\  \partial D_j,\ \ j\in \mathcal{I}_S,
\end{equation*}
if $D_j$ is a sound-soft obstacle;
\item[2)] the Neumann boundary condition
\begin{equation*}
\frac{\partial u}{\partial \nu}=0, \ \ \ \textrm{on}\  \partial D_j,\ \ j\in \mathcal{I}_H,
\end{equation*}
if $D_j$ is a sound-hard obstacle, where $\nu$ is the unit outward normal to $\partial D_j$; or
\item[3)] the impedance boundary condition
\begin{equation*}
\frac{\partial u}{\partial \nu} +\mathrm{i}k\lambda_j u=0,\ \ \ \textrm{on}\  \partial D_j,\ \ j\in \mathcal{I}_I,
\end{equation*}
if $D_j$ is an impedance obstacle, where $\lambda_j\in C^1(\partial D_j)$ is a complex-valued impedance function satisfying $\mathrm{Re} \lambda_j(x)\geq \lambda_0>0$ on $\partial D_j$.
\end{itemize}
In this way, the total field $u$ satisfies a mixed boundary condition on $\partial D=\bigcup_{j=1}^{N}\partial D_j$, which combines the Dirichlet, Neumann and impedance conditions on different components of $\partial D$. We remark that any of the index sets $\mathcal{I}_S$, $\mathcal{I}_H$, $\mathcal{I}_I$ is allowed to be empty, so that the classical single-type cases (purely sound-soft, sound-hard, or impedance obstacles) are included as special cases of this general setting. The unique solvability of the obstacle scattering problem follows from, e.g., \cite[Theorem 3.1]{kirsch2008factorization}.

It is known that the scattered fields $u^s$ of the above problems have an asymptotic expansion
\begin{equation}\label{farfield}
u^s(x)
=\frac{e^{\mathrm{i} \frac{\pi}{4}}}{\sqrt{8k\pi}}\frac{e^{\mathrm{i} kr}}{\sqrt{r}}\left\{u^{\infty}(\hat{x})+\mathcal{O}\left(\frac{1}{r}\right)\right\}\quad\mbox{as }\,r:=|x|\rightarrow\infty
\end{equation}
uniformly in all directions $\hat{x}=x/|x|$. The function $u^\infty(\hat{x})$ defined on $\mathbb{S}:=\{\hat{x}\ |\ \hat{x} \in \mathbb{R}^2, |\hat{x}|=1\}$ is known as the far-field pattern of $u^s$ due to the incident field $u^i$.

The inverse scattering problem considered in this paper is to determine the locations of the obstacles from the far-field pattern corresponding to a single incident wave, without a priori knowledge of the number of components or the boundary conditions imposed on them.

\section{Theoretical Foundations of the Equivalent-Medium Approach}\label{sec3}

In this section, we establish the theoretical foundations of the equivalent-medium approach, in which the original impenetrable obstacles are replaced by a penetrable inhomogeneous medium producing the same far-field pattern for a given incident wave. We investigate the geometric relationship between the filled-in supports of equivalent contrasts and the original obstacles and prove the existence of equivalent media under suitable assumptions. The numerical implementation of this approach is presented in the next section.

We first introduce the medium scattering problem. Let $u^{inc}$ denote an incident plane wave. Given a refractive index function 
$n:\mathbb{R}^2\to \mathbb{C}$, with $n\equiv 1$ outside a bounded set, the penetrable medium scattering problem is to find the total field $u=u^{inc}+u^s$, or equivalently the scattered field $u^s$, such that
\begin{equation}\label{direct2}
\left\{
\begin{array}{ll}
\Delta u+k^2 n u = 0
&\text{in } \mathbb{R}^2,\\[2pt]
\lim\limits_{r\to\infty}\sqrt{r}\bigl(\partial u^s/\partial r-\mathrm{i}ku^s\bigr)=0,
&r=|x|,
\end{array}\right.
\end{equation}
where the limit in the radiation condition is required to hold uniformly with respect to $\hat x=x/|x|\in\mathbb S$. 

Let $U$ denote the unbounded connected component of $\mathds{R}^2 \setminus \operatorname{ess\,supp}(1-n)$, where $\operatorname{ess\,supp}(1-n)$ represents the essential support of the contrast $1-n$ (i.e., the complement of the largest open set on which $1-n=0$ almost everywhere). We define the filled-in support of the contrast as $\operatorname{fill}(1-n) := \mathbb{R}^2 \setminus U$. Intuitively, this operation fills in any bounded holes enclosed by the medium, meaning that these interior regions are included in $\operatorname{fill}(1-n)$ even if the refractive index $n$ equals the background value within them.

We begin with an intersection property between the filled-in contrast support and the closure of the obstacle. This result is related to the far-field support framework for inverse source problems in~\cite{sylvester2006notions} and the intersection result for electromagnetic obstacles in~\cite{liu2026extended}.

\begin{lemma}\label{lemma3.1}
Let $D_1$ be a bounded medium scatterer with refractive index $n$, whose closure is the filled-in support of the contrast $1-n$, namely
$
\overline{D}_1
=
\operatorname{fill}(1-n).
$
Let $D_2$ be a bounded impenetrable obstacle region,
possibly consisting of multiple disjoint components,
such that $\mathbb{R}^2\setminus\overline{D}_2$ is
connected. If $D_1$ and $D_2$ generate the same nontrivial far-field pattern at the same wavenumber $k>0$, then $\overline{D}_1\cap\overline{D}_2\neq\varnothing$.
\end{lemma}

\begin{proof}
Assume that $\overline{D}_1 \cap \overline{D}_2 = \varnothing$.  
Let the scattered fields generated by the two scatterers be $u_1^s$ and $u_2^s$, and their corresponding far-field patterns be $u^\infty_1$ and $u^\infty_2$, respectively. Since the two scatterers produce the same far-field patterns
\[
u^\infty_1(\hat{x}) = u^\infty_2(\hat{x}),\quad \hat{x} \in \mathbb{S},
\]
from \cite[Theorem~2.14]{colton2019inverse}, it follows that, in $ \mathbb{R}^2 \setminus (\overline{D}_1 \cup \overline{D}_2) $,
\[
u^s_1(x) = u^s_2(x).
\]
We denote
\[
u^s(x) := u^s_1(x) = u^s_2(x).
\]
Since $u^s_1$ is defined in $\mathbb{R}^2 \setminus \overline{D}_1$ and $u^s_2$ is defined in $\mathbb{R}^2 \setminus \overline{D}_2$, and $\overline{D}_1 \cap \overline{D}_2 = \varnothing$, the fields $u^s$ defined in $\mathbb{R}^2 \setminus (\overline{D}_1 \cup \overline{D}_2)$ can be extended to the whole space $\mathbb{R}^2$.  
This means that $u^s$ is an entire solution to the Helmholtz in $\mathbb{R}^2$ satisfying the Sommerfeld radiation condition.

Let $D_r$ denote the ball centered at the origin with radius $r$, and let $\partial D_r$ be its boundary.  
Since $u^s$ satisfies the Sommerfeld radiation condition 
\[
\lim\limits_{{r}\rightarrow\infty}\sqrt{r}(\partial u^s/\partial r-{i}ku^s)=0,\ \ \ r=|x|,
\]
it follows that
\begin{equation}\label{eq2.7}
\int_{\partial D_r} \left[ \Big|\frac{\partial u^s}{\partial \nu}\Big|^2 + k^2|u^s|^2 + 2k\mathrm{Im}\left(u^s \frac{\partial \overline{u^s}}{\partial \nu}\right) \right]\, ds
= \int_{\partial D_r} \Big|\frac{\partial u^s}{\partial \nu}-\mathrm{i}ku^s\Big|^2 \, ds \to 0
\end{equation}
as $r \to \infty$, where $\nu$ denotes the unit outward normal to $\partial D_r$.  
Applying Green's first theorem in $D_r$ (see \cite[Eq.~(2.2)]{colton2019inverse}), we obtain
\begin{equation}\label{eq2.8}
\int_{\partial D_r} u^s \frac{\partial \overline{u^s}}{\partial \nu} \, ds
= \int_{D_r} \big( |\nabla u^s|^2 - k^2 |u^s|^2 \big)\, dx.
\end{equation}
Taking the imaginary part of \eqref{eq2.8} and substituting it into \eqref{eq2.7}, one has that
\begin{equation}\label{eq2.9}
\int_{\partial D_r} \Bigg( \Big|\frac{\partial u^s}{\partial \nu}\Big|^2 + k^2|u^s|^2 \Bigg)\, ds \to 0, \quad r \to \infty.
\end{equation}
Since both integrands in \eqref{eq2.9} are nonnegative, 
the definition of the far-field pattern \eqref{farfield} implies that 
the far-field pattern satisfies $u^\infty = 0$. 
In particular, as $u^\infty = u^\infty_1 = u^\infty_2$, it follows that $u^\infty_1 = u^\infty_2 = 0$, 
which contradicts the assumption that the far-field pattern is not identically zero. This completes the proof.
\end{proof}

Lemma~\ref{lemma3.1} shows that the filled-in support of the contrast of any equivalent medium must intersect the obstacle region. The following theorem strengthens this result by establishing that, under suitable additional assumptions, the filled-in support must intersect the closure of every connected component of the obstacle region.

\begin{theorem}\label{theorem3.2}
Let the assumptions of Lemma~\ref{lemma3.1} hold, and suppose that
\[
D_2=\bigcup_{j=1}^N D_{2,j},
\]
where $D_{2,j}$, $j=1,\ldots,N$, are the connected components of $D_2$. Assume further that $\mathbb R^2\setminus\overline{(D_1\cup D_2)}$ is connected and that the incident field associated with $D_2$ is a nontrivial entire solution of the Helmholtz equation (e.g., a plane wave). Then
\[
\overline D_1\cap\overline D_{2,j}\neq\varnothing,
\qquad j=1,\ldots,N,
\]
provided that, for each $j=1,\ldots,N$, one of the following conditions holds:
\begin{itemize}
    \item[1)] $D_{2,j}$ is sound-soft and $k^2$ is not a Dirichlet
    eigenvalue of $-\Delta$ in $D_{2,j}$;

    \item[2)] $D_{2,j}$ is sound-hard and $k^2$ is not a Neumann
    eigenvalue of $-\Delta$ in $D_{2,j}$;

    \item[3)] $D_{2,j}$ is an impedance obstacle.
\end{itemize}
\end{theorem}

\begin{proof}
Suppose, to the contrary, that for some $j$, $\overline D_1\cap\overline D_{2,j}=\varnothing$. Let $u_1^i$ and $u_2^i$ be the incident fields for the medium scatterer $D_1$ and the impenetrable scatterer $D_2$, respectively, and let $u_1^s$ and $u_2^s$ be the corresponding scattered fields. The total field associated with $D_2$ is denoted by $u_2:=u_2^i+u_2^s$. The two incident fields need not be identical.

Since the two scatterers generate the same far-field pattern, it follows from \cite[Theorem~2.14]{colton2019inverse} that
\begin{equation}\label{u1u2eq}
u_1^s=u_2^s
\qquad\text{in }
\mathbb R^2\setminus\overline{(D_1\cup D_2)}.
\end{equation}
Define
\[
v:=u_2^i+u_1^s.
\]
Since $\overline D_1\cap\overline D_{2,j}=\varnothing$, the scattered
field $u_1^s$ satisfies the Helmholtz equation in a neighborhood of
$\overline D_{2,j}$. Hence, 
\[
\Delta v+k^2v=0
\qquad\text{in }D_{2,j}.
\]
Moreover, in an exterior neighborhood of $\partial D_{2,j}$,
\[
v=u_2^i+u_1^s
 =u_2^i+u_2^s
 =u_2.
\]
Since $v$ is smooth across $\partial D_{2,j}$,
its interior and exterior traces, including the normal
derivatives, coincide. Consequently, $v$ satisfies
the same homogeneous boundary condition as $u_2$
on $\partial D_{2,j}$.

If $D_{2,j}$ is sound-soft, then $v=0$ 
on $\partial D_{2,j}$. Since $k^2$ is not a Dirichlet eigenvalue of $-\Delta$ in $D_{2,j}$, it follows that $v=0$ in $D_{2,j}$; If $D_{2,j}$ is sound-hard, then ${\partial v}/{\partial\nu}=0$ on $\partial D_{2,j}$. Since $k^2$ is not a Neumann eigenvalue of $-\Delta$ in
$D_{2,j}$, again $v=0$ in $D_{2,j}$; If $D_{2,j}$ is an impedance obstacle, then $\frac{\partial v}{\partial\nu}
+ik\lambda_j v=0$ on $\partial D_{2,j}$, where $\mathrm{Re} \lambda_j(x)\geq \lambda_0>0$ on $\partial D_{2,j}$. Green's first identity gives
\[
\int_{D_{2,j}}
\left(|\nabla v|^2-k^2|v|^2\right)\,dx
=
\int_{\partial D_{2,j}}
\overline{v}\frac{\partial v}{\partial\nu}\,ds.
\]
Using the impedance boundary condition, we obtain
\[
\int_{D_{2,j}}
\left(|\nabla v|^2-k^2|v|^2\right)\,dx
=
-\mathrm{i}k\int_{\partial D_{2,j}}
\lambda_j(x)|v|^2\,ds.
\]
The left-hand side is real. Taking the imaginary part of the above
identity therefore yields
\[
\int_{\partial D_{2,j}}
\mathrm{Re}\lambda_j(x)|v|^2\,ds=0.
\]
Since $\mathrm{Re}\lambda_j(x)\geq\lambda_0>0$ on
$\partial D_{2,j}$, 
it follows that $v=0$ almost everywhere on $\partial D_{2,j}$.
Moreover, as $v$ satisfies the Helmholtz equation in a neighborhood of $\overline D_{2,j}$, it is analytic there by \cite[Theorem~2.2]{colton2019inverse}. Hence, by continuity,
\[
v=0
\qquad\text{on }\partial D_{2,j}.
\]
The impedance boundary condition then further implies
\[
\frac{\partial v}{\partial\nu}=0
\qquad\text{on }\partial D_{2,j}.
\]
Thus both the Dirichlet and Neumann traces of $v$ vanish on
$\partial D_{2,j}$. By the uniqueness of the Cauchy problem for the
Helmholtz equation (see \cite[Theorem~2.3]{colton2019inverse}), $v=0$ in $D_{2,j}$.

Thus, in all three cases, we conclude that $v=0$ in $D_{2,j}$. Since $v=u_2^i+u_1^s$ satisfies the Helmholtz equation in the connected domain $\mathbb{R}^2\setminus\overline{D}_1$, it is analytic in this region by \cite[Theorem~2.2]{colton2019inverse}. By the uniqueness of analytic continuation, the fact that $v$ vanishes on the open subset $D_{2,j}$ implies that $v=0$ throughout the entire connected domain $\mathbb{R}^2\setminus\overline{D}_1$. Hence
\begin{equation}\label{equius}
u_1^s=-u_2^i
\qquad\text{in }\mathbb R^2\setminus\overline D_1,
\end{equation}
which leads to a contradiction, since $u_1^s$ satisfies the Sommerfeld radiation condition, whereas the nontrivial entire Helmholtz solution $u_2^i$ does not, by an argument similar to that used in the proof of Lemma~\ref{lemma3.1}. 
This contradiction establishes that
\[
\overline D_1\cap\overline D_{2,j}\neq\varnothing.
\]
Since $j$ was arbitrary, the assertion follows.
\end{proof}

\begin{remark}\label{remark3.3}
The additional assumptions in Theorem~\ref{theorem3.2} are not overly restrictive. First, the restriction on the incident field can be relaxed to accommodate point-source waves and their finite superpositions with entire Helmholtz solutions, provided that the source points are distinct and lie outside $\overline{D}_2$. To see this, we observe that the argument in the proof of Theorem~\ref{theorem3.2} still yields $v:=u_2^i+u_1^s=0$ in $D_{2,j}$. By the analyticity of $v$ and the connectedness of the domain, $v$ must vanish identically in the unbounded connected component of $\mathbb{R}^2 \setminus \overline{D}_2$. In this unbounded region, the scattered fields coincide ($u_1^s = u_2^s$), which dictates that the total field $u_2 = u_2^i + u_2^s$ vanishes there. Consequently, by analytic continuation, $u_2$ vanishes throughout the entire exterior of $D_2$ (excluding the source points). This contradicts the fact that any point-source term with a nonzero coefficient possesses a nonremovable singularity at the source location. Second, the Dirichlet and Neumann eigenvalues of $-\Delta$ in each bounded component $D_{2,j}$ form discrete sets with no finite accumulation points (see \cite[Theorem~6.8]{borthwick2020spectral}). Hence, the corresponding non-eigenvalue conditions are satisfied for all $k>0$, except at a discrete set of wavenumbers.
\end{remark}

Lemma~\ref{lemma3.1} and Theorem~\ref{theorem3.2} establish geometric constraints on the filled-in supports of equivalent contrasts, showing that they must intersect the obstacle and, under additional assumptions, each of its connected components. A natural question is whether such an equivalent medium scatterer exists. The following theorem gives an affirmative answer.

\begin{theorem}\label{theorem3.4}
Let $u^{s}$ be the scattered field of the obstacle scattering problem \eqref{direct1},
with far-field pattern $u^{\infty}$. Then, for every $d\in\mathbb S$, there exist a constant $A>0$, a radiating field $\widetilde u^{s}\in H^{2}_{\mathrm{loc}}(\mathbb R^{2})$, and a refractive index $n$ satisfying $1-n\in L^{2}(\mathbb R^{2})$ and $\operatorname*{ess\,supp}(1-n)\subset\overline D$, such that the total field $\widetilde u(x):=A e^{\mathrm ikx\cdot d}+\widetilde u^{s}(x)$ satisfies
\[
\Delta\widetilde u+k^{2}n\,\widetilde u=0
\qquad\text{a.e. in }\mathbb R^{2},
\]
and
\[
\widetilde u^{s}=u^{s}
\qquad\text{in }\mathbb R^{2}\setminus\overline D.
\]
Consequently, $\widetilde u^{s}$ has the far-field pattern
$u^{\infty}$.
\end{theorem}

\begin{proof}
Fix $d\in\mathbb S$ and choose $R>0$ such that $\overline D\subset B_R$. Let $u=u^{i}+u^{s}$ denote the total field of the obstacle scattering problem~\eqref{direct1}, where $u^{i}$ is the incident wave. By the well-posedness of this problem (see, e.g., \cite[Chapter~3]{kirsch2008factorization}), we have
$u^{s}\in H^{1}_{\mathrm{loc}}(\mathbb R^{2}\setminus\overline D)$, 
where, as customary for exterior domains, this means that
$u^{s}\in H^{1}(B_{\rho}\setminus\overline D)$ 
for every $\rho>0$ such that $\overline D\subset B_{\rho}$.

\smallskip
\emph{Step 1: exterior $H^2$-regularity.}
We first prove that
\begin{equation}\label{H2}
u^s\in H^2(B_R\setminus\overline D).
\end{equation}

Since $u^s$ satisfies the Helmholtz equation in $\mathbb R^2\setminus\overline D$ and belongs to $H^1_{\mathrm{loc}}(\mathbb R^2\setminus\overline D)$, interior elliptic regularity gives $u^s\in H^2_{\mathrm{loc}}(\mathbb R^2\setminus\overline D)$ 
(see \cite[Theorem~4.16]{mclean2000strongly}). Therefore, to prove \eqref{H2}, it remains to establish $H^2$-regularity up to the boundary $\partial D$. Since $\partial D$ is of class $C^2$, we use the local boundary regularity result in \cite[Theorem~4.18]{mclean2000strongly} on each boundary component.

On each sound-soft component $\partial D_j$, the Dirichlet boundary condition gives
\[
u^s=-u^{i}
\qquad\text{on }\partial D_j.
\]
Since $u^{i}$ is smooth near $\partial D$, the Dirichlet trace of $u^s$ is smooth. In particular,
\[
u^s|_{\partial D_j}\in H^{3/2}(\partial D_j).
\]
Hence, the local Dirichlet regularity result in \cite[Theorem~4.18]{mclean2000strongly} yields $H^2$-regularity up to each sound-soft boundary component.

On each sound-hard component $\partial D_j$, the Neumann boundary condition gives
\[
\frac{\partial u^s}{\partial \nu}
=
-\frac{\partial u^{i}}{\partial \nu} \qquad\text{on }\partial D_j.
\]
Given the smoothness of the incident field $u^i$ and the $C^2$ regularity of the boundary $\partial D_j$, the Neumann boundary data satisfies 
\[
\frac{\partial u^s}{\partial \nu} \in C^1(\partial D_j) \subset H^{1/2}(\partial D_j).
\]
To apply the local Neumann regularity result, we write the Helmholtz equation in the shifted form
\[
(-\Delta+1)u^s=(k^2+1)u^s.
\]
Since $u^s\in H^1$ locally up to the boundary, the right-hand side belongs to $L^2$ in a sufficiently small neighborhood of each sound-hard boundary component. Therefore, the local Neumann regularity result in \cite[Theorem~4.18]{mclean2000strongly} yields $H^2$-regularity up to each sound-hard boundary component.

On each impedance component $\partial D_j$, the total field $u=u^i+u^s$ belongs to $H^1$ locally up to the boundary. By the trace theorem,
\[
u|_{\partial D_j} \in H^{1/2}(\partial D_j).
\]
Given $\lambda \in C^1(\partial D)$, multiplication by $\lambda$ is bounded on $H^{1/2}(\partial D_j)$, so 
\[
\lambda u|_{\partial D_j} \in H^{1/2}(\partial D_j).
\] 
Furthermore, since $u$ satisfies the Helmholtz equation, Green's first identity ensures that the weak normal derivative 
\[
\frac{\partial u}{\partial \nu} \in H^{-1/2}(\partial D_j)
\]
is well-defined. The impedance condition
\[
\frac{\partial u^s}{\partial \nu} = -\frac{\partial u^{i}}{\partial \nu} - \mathrm{i}k\lambda u \quad \text{on } \partial D_j
\]
Consequently, the Neumann data exhibits higher regularity. In view of the smoothness of $u^i$, the right-hand side of the impedance condition belongs to $H^{1/2}(\partial D_j)$. Since $H^{1/2}(\partial D_j) \subset H^{-1/2}(\partial D_j)$, this implies
\[
\frac{\partial u^s}{\partial \nu} \in H^{1/2}(\partial D_j).
\]
As in the Neumann case, this yields $H^2$-regularity up to each impedance boundary component.

Finally, since $\overline D\subset B_R$, the outer boundary $\partial B_R$ lies in the region where interior elliptic regularity applies. Combining this with the $H^2$-regularity established near $\partial D$, a finite covering argument gives $u^s\in H^2(B_R\setminus\overline D)$. This proves \eqref{H2}.

\smallskip
\emph{Step 2: extension across $\partial D$.}
Since $\partial D$ and $\partial B_R$ are disjoint and both of class $C^2$, the bounded domain $B_R\setminus\overline D$ has a $C^2$ boundary. Hence, by the Sobolev extension theorem \cite[Theorem~A.4]{mclean2000strongly}, there exists a bounded linear extension operator
\[
E:H^2(B_R\setminus\overline D)\longrightarrow H^2(\mathbb R^2)
\]
such that
\[
(Eu^s)|_{B_R\setminus\overline D}=u^s
\qquad\text{a.e. in }B_R\setminus\overline D.
\]
Set
\[
v:=\bigl(Eu^s\bigr)|_{B_R}\in H^2(B_R).
\]
By the Sobolev embedding theorem in two dimensions (see, e.g., \cite[Section~5.6.3]{evans2022partial}), we have $H^2(B_R)\hookrightarrow C(\overline{B_R})$, and we identify $v$ with its continuous representative. In particular, $M:=\max_{x\in\overline D}|v(x)|<\infty$.

\smallskip
\emph{Step 3: Construction of $\widetilde u^s$ and $n$.}
Fix $A>M$ and define
\[
\widetilde u^{inc}(x)=Ae^{\mathrm{i}kx\cdot d},
\qquad
\widetilde u^s(x)=
\begin{cases}
v(x), & x\in\overline D,\\
u^s(x), & x\in\mathbb R^2\setminus\overline D.
\end{cases}
\]
Since $v=u^s$ a.e. in $B_R\setminus\overline D$, the function
$\widetilde u^s$ agrees with $v$ a.e. in $B_R$ and with $u^s$ outside $\overline D$. Consequently,
\[
\widetilde u^s\in H^2_{\mathrm{loc}}(\mathbb R^2).
\]
Moreover, $\widetilde u^s$ is radiating, since it coincides with $u^s$ outside $\overline D$.

Set $\widetilde u=\widetilde u^{inc}+\widetilde u^s$. By the choice of $A$,
\[
|\widetilde u(x)|
\geq A-|v(x)|
\geq A-M>0,
\qquad x\in\overline D.
\]
Thus, $1/\widetilde u\in L^\infty(D)$, and we may define
\begin{equation}\label{n_construction}
n(x)=
\begin{cases}
\displaystyle
1-\frac{\Delta v(x)+k^2v(x)}
{k^2\widetilde u(x)},
&\text{a.e. in }D,\\
1,&x\in\mathbb R^2\setminus D.
\end{cases}
\end{equation}
Since $v\in H^2(B_R)$ and $1/\widetilde u\in L^\infty(D)$, we obtain
\begin{equation}\label{eqn}
1-n\in L^2(\mathbb R^2),
\qquad
\operatorname{ess\,supp}(1-n)
\subset\overline D.
\end{equation}

Finally, since $\widetilde u^{inc}$ satisfies the Helmholtz equation, by the definition of $n$,
\[
\Delta\widetilde u+k^2n\widetilde u
=
\Delta \widetilde u +k^2 \widetilde u-k^2(1-n)\widetilde u
=
\Delta v+k^2v-k^2(1-n)\widetilde u
=0
\]
almost everywhere in $D$. In $\mathbb R^2\setminus\overline D$, we have $n=1$ and $\widetilde u^s=u^s$, the same equation holds in the exterior. As $\partial D$ has Lebesgue measure zero,
we conclude that
\[
\Delta\widetilde u+k^2n\widetilde u=0
\qquad\text{a.e. in }\mathbb R^2.
\]
Furthermore, $\widetilde u^s=u^s$ outside $\overline D$, so $\widetilde u^s$ has the same far-field pattern $u^\infty$ as the original obstacle scatterer. This completes the proof.
\end{proof}

Theorem~\ref{theorem3.4} shows that the far-field pattern generated by an impenetrable obstacle can be reproduced by a penetrable medium whose contrast is supported in $\overline D$, for any prescribed plane-wave incident direction and a suitably chosen amplitude. The resulting refractive index is generally complex-valued, with its contrast belonging to $L^2(\mathbb R^2)$. Moreover, the construction allows considerable freedom in the choice of the equivalent medium.

\begin{remark}\label{remark3.5}
The construction in Theorem~\ref{theorem3.4} can be extended in two respects. First, if $u^s$ admits an $H^2$-regular Helmholtz continuation to the exterior of a smaller $C^2$ domain $D'\subset D$ with connected exterior, the same construction yields an equivalent medium with $\operatorname{ess\,supp}(1-n)\subset\overline{D'}$. Second, the amplitude condition $A>M$ can be relaxed, as it is imposed only to ensure that the total field $Ae^{\mathrm{i}kx\cdot d}+\widetilde u^s$ does not vanish on the closure of the chosen medium region. This condition is sufficient but not necessary. In particular, the choice $A=1$ is admissible provided that an interior extension $\widetilde u^s$ can be constructed such that $e^{\mathrm{i}kx\cdot d}+\widetilde u^s$ is nonvanishing on the closure of that region. Although the existence of such an extension is not guaranteed, the freedom in choosing the interior extension may allow this condition to be satisfied.
\end{remark}

\section{Numerical Implementation of the Equivalent-Medium Approach}\label{sec4}

Motivated by the theoretical results established in Section~\ref{sec3}, we propose an equivalent-medium approach to obstacle localization using the far-field pattern $u^\infty$ corresponding to a single incident wave. The key idea is to seek an equivalent refractive index that not only reproduces the measured far-field pattern, but also induces a contrast function with small spatial support. Theorem~\ref{theorem3.4} establishes the existence of equivalent media with contrasts supported within the obstacle region, while Lemma~\ref{lemma3.1} and Theorem~\ref{theorem3.2} provide geometric constraints on their filled-in contrast supports, including an intersection property for each obstacle component under suitable assumptions. These results motivate the search for a spatially localized contrast, whose magnitude serves as an indicator of obstacle locations.

\begin{figure}[htbp]
\centering
\includegraphics[width=0.5\textwidth]{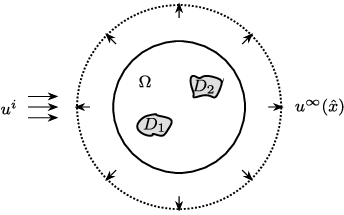}
\caption{Illustration of the computational domain for inverse obstacle scattering.}
\label{fig1}
\end{figure}

Let $\Omega\subset\mathbb{R}^2$ be a bounded computational domain such that $\overline D\subset\Omega$, serving as an a priori search region for the unknown obstacle. For simplicity, we take $\Omega$ to be a disk centered at the origin with radius $R_\Omega$. The computational configuration is illustrated in Figure~\ref{fig1}.

To implement this approach, we employ a Fourier-feature-enhanced physics-informed neural network (PINN) to reconstruct an equivalent medium governed by the scattering problem~\eqref{direct2} that reproduces the measured far-field pattern under the unit-amplitude incident plane wave $u^{inc}(x)=e^{\mathrm{i}kx\cdot d}$, where $d=(\cos\alpha,\sin\alpha)$ and $\alpha$ denotes the incident angle. For simplicity, throughout this section, $u^s$ and $u=u^{inc}+u^s$ denote the scattered and total fields associated with the equivalent medium, respectively.

\subsection{Network architecture}\label{4.1}

We employ two neural networks, referred to as FieldNet and MediumNet, to jointly approximate the scattered field and the equivalent refractive index on the computational domain $\Omega$, following the physics-informed neural network (PINN) framework (see \cite{raissi2019physics}).

Standard multi-layer perceptrons (MLPs) with spatial coordinates as inputs are known to exhibit spectral bias, tending to learn low-frequency components more readily than high-frequency ones (see \cite{rahaman2019spectral}). In the present problem, the scattered field $u^s$ may exhibit oscillations on the wavelength scale, while the contrast $n-1$ is expected to be spatially localized, potentially exhibiting sharp variations near the edges of its support. These features can be challenging for standard MLPs to capture accurately, motivating the use of Fourier feature mappings.

To address this issue, we adopt the Fourier feature mapping introduced in \cite{tancik2020fourier}. By augmenting the spatial coordinates with sinusoidal functions at multiple frequencies, this mapping facilitates the representation of high-frequency variations. Let $\bar x=x/R_\Omega$ denote the normalized spatial coordinate. Given a matrix $B\in\mathbb R^{P\times 2}$, the Fourier feature map is defined by
\begin{equation}\label{eq:fourier_feature}
\gamma_B(x)
=\bigl[\bar x,\;\sin(2\pi B\bar x),\;\cos(2\pi B\bar x)\bigr]
\in\mathbb R^{2+2P},
\end{equation}
where the entries of $B$ are independently sampled from $\mathcal N(0,\sigma^2)$ and remain fixed throughout training. The parameter $\sigma$ controls the range of frequencies represented by the mapping, with larger values generally introducing higher-frequency features. 

The inputs and outputs of FieldNet and MediumNet are given by
\begin{equation}\label{eq:two_nets}
\begin{aligned}
\text{FieldNet } \mathcal F_u(\,\cdot\,;\theta_u)
&:\ \gamma_{B_u}(x)
\mapsto (u^s_{\mathrm{re}},u^s_{\mathrm{im}}),\\
\text{MediumNet } \mathcal F_n(\,\cdot\,;\theta_n)
&:\ \gamma_{B_n}(x)
\mapsto (q_{\mathrm{re}}, q_{\mathrm{im}}),
\end{aligned}
\end{equation}
where $\theta_u$ and $\theta_n$ denote the trainable parameters of FieldNet and MediumNet, respectively. The input feature vectors
$\gamma_{B_u}(x)$ and $\gamma_{B_n}(x)$ are generated using independent projection matrices $B_u\in\mathbb R^{P_u\times 2}$ and
$B_n\in\mathbb R^{P_n\times 2}$, with corresponding frequency scales $\sigma_u$ and $\sigma_n$. This allows the frequency distributions of the Fourier features to be adjusted independently
for the two networks. The outputs of FieldNet represent the real and imaginary parts of the scattered field $u^s=u^s_{\mathrm{re}}+\mathrm{i}u^s_{\mathrm{im}}$, while those of MediumNet define a complex-valued auxiliary field $q=q_{\mathrm{re}}+\mathrm{i}q_{\mathrm{im}}$, which is used to construct the refractive index through the parameterization
\begin{equation}\label{eq4.3}
n(x)=1+
\left(1-\frac{|x|^2}{R_\Omega^2}\right)q(x),
\qquad x\in\Omega.
\end{equation}
The factor $1-|x|^2/R_\Omega^2$ in \eqref{eq4.3} enforces the background value $n=1$ on the computational boundary $\partial\Omega$ as a hard constraint, ensuring consistency with the homogeneous background medium outside $\Omega$.

Each network consists of an input layer, a sequence of residual blocks with $\tanh$ activation functions, and a linear output layer. The network widths, numbers of residual blocks, and Fourier feature parameters used in the numerical experiments
are specified in Section~5.

\subsection{Loss function}\label{subsec:loss}

The parameters $\theta_u$ and $\theta_n$ are determined by minimizing a composite loss consisting of four terms. These terms enforce the governing medium equation in $\Omega$, the outgoing radiation condition through a Dirichlet-to-Neumann (DtN) boundary constraint, consistency with the measured far-field data, and a sparsity constraint on the reconstructed refractive-index contrast, respectively.

Since the incident field satisfies $\Delta u^{inc} + k^2 u^{inc} = 0$ in the background medium, substituting $u = u^{inc} + u^s$ into \eqref{direct2} yields the governing equation for $u^s$ in $\Omega$:
\begin{equation*}
    \Delta u^s(x) + k^2 u^s(x) = -k^2 \bigl(n(x)-1\bigr) u(x), \quad x \in \Omega .
\end{equation*}
Accordingly, the \textbf{PDE loss}  over $\Omega$ is given by
\begin{equation}\label{eq:pde_loss}
\mathcal{L}_{\mathrm{PDE}}=\frac{1}{N_{\Omega}}
\sum_{j=1}^{N_{\Omega}}\left|\frac{1}{k^2}\Delta u^s(x_j)+u^s(x_j)
+\bigl(n(x_j)-1\bigr)u(x_j)\right|^2.
\end{equation}
where $\{x_j\}_{j=1}^{N_{\Omega}}$ denotes the collocation points in $\Omega$, and the derivatives are evaluated by automatic differentiation.

To account for the outgoing radiation condition on the bounded computational domain, we impose an exterior Dirichlet-to-Neumann (DtN) boundary constraint on $\partial\Omega$. For the homogeneous exterior Helmholtz problem, the exact DtN condition is equivalent to the Sommerfeld radiation condition, allowing the unbounded scattering problem to be reformulated on a bounded domain~\cite{song2026alternately}. Since $\Omega$ is the disk of radius $R_\Omega$ and the exterior medium is
homogeneous, the outgoing scattered field satisfies
\begin{equation*}
\partial_\nu u^s
=\mathcal T_k u^s
\qquad\text{on }\partial\Omega,
\end{equation*}
where $\nu$ is the outward unit normal to $\Omega$ and $\mathcal T_k$ denotes the exterior DtN operator. For a boundary function $f(\theta)=\sum_{m\in\mathbb Z}\widehat f_m e^{\mathrm{i}m\theta}$,
the DtN operator on the circle is given by
\begin{equation*}
\mathcal T_k f
= \sum_{m\in\mathbb Z}
k\frac{H_m^{(1)\prime}(kR_\Omega)}
       {H_m^{(1)}(kR_\Omega)}
\widehat f_m e^{\mathrm{i}m\theta},
\end{equation*}
where $H_m^{(1)}$ is the Hankel function of the first kind of order $m$, and the prime denotes differentiation with respect to its argument. For numerical implementation, the Fourier series is truncated to modes $|m|\leq J$. Let $\mathcal P_J$ denote the projection onto these Fourier modes, and let $\mathcal T_{k,J}$ denote the corresponding truncated DtN operator. The \textbf{DtN boundary loss} is defined by
\begin{equation}\label{eq:dtn_loss}
\mathcal L_{\mathrm{DtN}}
=
\frac{1}{N_{\partial\Omega}}
\sum_{j=1}^{N_{\partial\Omega}}
\left|
\mathcal P_J(\partial_\nu u^s)(x_j)
-
\mathcal T_{k,J} u^s(x_j)
\right|^2,
\end{equation}
where $\{x_j\}_{j=1}^{N_{\partial\Omega}}$ are uniformly distributed points on $\partial\Omega$. The normal derivatives are computed by automatic differentiation, while the truncated DtN operator is evaluated using the fast Fourier transform (FFT).

We enforce consistency between the predicted and measured far-field patterns, where the prediction is obtained from the reconstructed medium and total field in $\Omega$ through the Lippmann--Schwinger integral equation (see
\cite[Theorem~8.3]{colton2019inverse}), which applies here since the
network output $n$ is smooth and bounded and is extended by $1$ outside
$\Omega$:
\begin{equation}\label{eq:ls_equation}
    u(x) = u^{inc}(x) + k^2\int_{\Omega} G(x, y) \, \bigl(n(y)-1\bigr) u(y) \, dy, \quad x \in \mathbb{R}^2,
\end{equation}
where $G(x, y) = \frac{\mathrm{i}}{4} H_0^{(1)}(k|x - y|)$ is the free-space fundamental solution of the Helmholtz equation and $H_0^{(1)}$ denotes the Hankel function of the first kind of order zero. From \eqref{eq:ls_equation} and $u = u^{inc} + u^s$, the scattered field can be written as
\begin{equation}\label{eq:scattered_integral}
    u^s(x) = k^2\int_{\Omega} G(x, y) \, \bigl(n(y)-1\bigr) u(y) \, dy.
\end{equation}
 Suppose that the far-field data are sampled at $M$ observation angles $\{\theta_m\}_{m=1}^M$, and let $\hat{x}_m = (\cos\theta_m, \sin\theta_m)$ denote the corresponding unit observation directions. Combining \eqref{eq:scattered_integral} with the asymptotic expansion \eqref{farfield}, the predicted far-field pattern is
\begin{equation}\label{eq:pred_far_field}
    u^\infty_{\mathrm{pred}}(\hat{x}_m)
    =
    \frac{e^{\mathrm{i}\pi/4}}{\sqrt{8\pi k}}
    \, k^2 \int_\Omega
    e^{-\mathrm{i} k \hat{x}_m\cdot y}
    \bigl(n(y)-1\bigr) u(y)
    \,dy.
\end{equation}
The integral is approximated numerically on a fixed quadrature grid in $\Omega$. The relative far-field \textbf{data loss} is
then defined by
\begin{equation}\label{eq:data_loss}
\mathcal L_{\mathrm{Data}}
=
\frac{
\sum_{m=1}^M
\left|
u^\infty_{\mathrm{pred}}(\hat x_m)
-u^\infty_{\mathrm{meas}}(\hat x_m)
\right|^2
}{
\sum_{m=1}^M
\left|u^\infty_{\mathrm{meas}}(\hat x_m)\right|^2
+\varepsilon
},
\end{equation}
where $\varepsilon>0$ is a small constant introduced for numerical stability.

To reduce the ill-posedness of the inverse problem and improve obstacle localization, we introduce a smoothed $L^0$-type \textbf{sparsity regularization term} for the unknown contrast $n-1$:
\begin{equation}\label{eq:combined_regularity}
\mathcal L_{\mathrm{Reg}} = \frac{1}{N_{\Omega}} \sum_{j=1}^{N_{\Omega}} \frac{|n(z_j)-1|^2} {|n(z_j)-1|^2+\tau^2},
\end{equation}
where $\{z_j\}_{j=1}^{N_{\Omega}}$ are sampling points in $\Omega$ and $\tau>0$ is a smoothing parameter. As $\tau\to0^+$, the function $t^2/(t^2+\tau^2)$ approaches the indicator of $t\neq0$. Thus, for sufficiently small $\tau$ and uniformly distributed sampling points, $\mathcal L_{\mathrm{Reg}}(\tau)$ approximates the fraction of $\Omega$ occupied by the nonzero contrast. Since the contrast also appears as an unknown in the far-field integral representation underlying the data loss, this term introduces a spatial sparsity prior that helps regularize the ill-posed inversion while promoting a localized contrast distribution for obstacle localization.

The total loss is defined as
\begin{equation}\label{eq:total_loss}
   \mathcal L_{\mathrm{Total}} = \lambda_{\mathrm{PDE}} \mathcal{L}_{\mathrm{PDE}} + \lambda_{\mathrm{DtN}}\mathcal L_{\mathrm{DtN}}+\lambda_{\mathrm{Data}} \mathcal{L}_{\mathrm{Data}} +\lambda_{\mathrm{Reg}}
\mathcal L_{\mathrm{Reg}},
\end{equation}
where $\lambda_{\mathrm{PDE}}$, $\lambda_{\mathrm{DtN}}$, $\lambda_{\mathrm{Reg}}$, and $\lambda_{\mathrm{Data}}$ are fixed loss weights.

\section{Numerical Experiments }\label{sec5}
In this section, we present numerical examples to evaluate the effectiveness of the proposed equivalent-medium approach, implemented using PINNs, in localizing obstacles from far-field data corresponding to a single incident wave. The unknown obstacles are assumed to be contained in the disk
\[
    \Omega=\{x\in\mathbb{R}^2:|x|\leq 10\},
\]
which serves as the computational domain for reconstruction.

The test configurations consist of one, two, or three disjoint obstacles, each obtained by translating one of three reference geometries by a prescribed vector $\mathbf{c}$. These reference geometries include a triangle-shaped domain with boundary parameterization
\[
    (1.5+0.225\cos 3\theta)(\cos\theta,\sin\theta),
    \qquad \theta\in[0,2\pi],
\]
a peanut-shaped domain with boundary parameterization
\[
    \sqrt{4\cos^2\theta+\sin^2\theta}(\cos\theta,\sin\theta),
    \qquad \theta\in[0,2\pi],
\]
and a kite-shaped domain with boundary parameterization
\[
    (1.2\cos\theta,\,
    0.8\sin\theta+0.52\cos 2\theta+0.52),
    \qquad \theta\in[0,2\pi].
\]
The specific geometries and displacement vectors used in each experiment are specified below. 

The synthetic far-field data are generated using a boundary integral equation method. Unless otherwise stated, the wavenumber is fixed at $k=1$, and the incident field is a single plane wave $u^i(x)=e^{ikx\cdot d_0}$ with $d_0=(\sqrt{2}/2,\sqrt{2}/2)$. For all cases involving impedance boundary conditions, the impedance parameter is set to $\lambda=1$. The boundary of each obstacle is discretized using $200$ quadrature points. For full-aperture measurements, the far-field pattern is evaluated at $M=60$ observation directions uniformly distributed on the unit circle. Gaussian noise with a relative level of $3\%$ is then added according to
\begin{equation*}
    u^\infty_{\mathrm{noisy}} = u^\infty_{\mathrm{meas}} + \delta \frac{\eta}{\|\eta\|}\,\|u^\infty_{\mathrm{meas}}\|,
\end{equation*}
where $u^\infty_{\mathrm{meas}}:=(u^\infty(\hat{x}_1),\cdots, u^\infty(\hat{x}_M))$ denotes the discrete far-field data vector, $\delta=0.03$ is the prescribed
relative noise level, and $\eta\in\mathbb{C}^M$ is a complex
Gaussian random vector whose real and imaginary parts consist of independent
standard normal random variables. For reproducibility, the random seed is set to $42$ in the Python implementation for all numerical examples. 

The equivalent-medium reconstruction is performed without prescribing the boundary-condition type of each component in the inversion model. Unless otherwise specified in an individual example, the numerical settings described below are used.

The incident field used for the equivalent-medium reconstruction is independently chosen as the plane wave $u^{\mathrm{inc}}(x)=e^{ikx\cdot d}$ with $d=(\sqrt3/2,1/2)$. FieldNet and MediumNet employ the Fourier feature maps defined in \eqref{eq:fourier_feature}, with $(P_u,P_n)=(64,32)$ and $\sigma_u=\sigma_n=1$. Each network consists of a linear input layer followed by three residual blocks using the $\tanh$ activation function. The hidden-layer widths are $128$ and $64$ for FieldNet and MediumNet, respectively. The output layer of MediumNet is initialized to produce $q=0$, so that the initial refractive index coincides with the background value $n=1$. The hard boundary constraint \eqref{eq4.3} ensures that $n=1$ holds exactly on $\partial\Omega$.

For spatial discretization, a uniform $100\times100$ Cartesian grid is generated over $[-10,10]^2$, and only the points inside $\Omega$ are retained to evaluate the PDE loss $\mathcal L_{\mathrm{PDE}}$, the far-field integral in \eqref{eq:pred_far_field} and the sparsity regularization term $\mathcal L_{\mathrm{Reg}}$. The DtN boundary loss $\mathcal L_{\mathrm{DtN}}$ is evaluated using $2000$ uniformly distributed points on $\partial\Omega$, with the Fourier series truncated to modes $|m|\leq100$. Within each experiment, all sampling points remain fixed throughout training.

The networks are trained for $20000$ epochs using the Adam optimizer with a learning rate of $10^{-5}$. The loss weights are set to $\lambda_{\mathrm{PDE}}=2.0$, $\lambda_{\mathrm{Data}}=1.0$, $\lambda_{\mathrm{DtN}}=1.0$, and $\lambda_{\mathrm{Reg}}=0.3$. The threshold $\varepsilon$ in the data loss \eqref{eq:data_loss} is set to $10^{-8}$ and the threshold $\tau$ in the sparsity regularization \eqref{eq:combined_regularity} is set to $0.05$. These values are chosen to balance physical consistency, far-field data fidelity, and regularization. A relatively larger weight is assigned to the PDE loss to promote physical consistency, while the far-field and DtN losses provide complementary data and boundary constraints. The moderate regularization weight helps suppress spurious refractive-index variations in the background while preserving the refractive-index contrast within obstacle regions. The parameter $\tau$ controls the transition scale of the sparsity penalty and should not be chosen too small. For fixed nonzero contrast magnitudes, the regularization gradient tends to zero as $\tau\to 0$, which can limit the suppression of background perturbations during optimization.


\textbf{Example 1: Reconstruction of individual obstacles.}
In this example, we consider three separate reconstruction cases involving obstacles with different shapes and boundary conditions: a triangle-shaped sound-soft obstacle, a peanut-shaped sound-hard obstacle, and a kite-shaped impedance obstacle, translated by $\mathbf{c}_1=(2,3)$, $\mathbf{c}_2=(-3,0)$, and $\mathbf{c}_3=(2,-5)$, respectively.

\begin{figure}[htbp]
\centering
\begin{subfigure}[b]{0.33\linewidth}
    \centering
    \includegraphics[width=\linewidth]{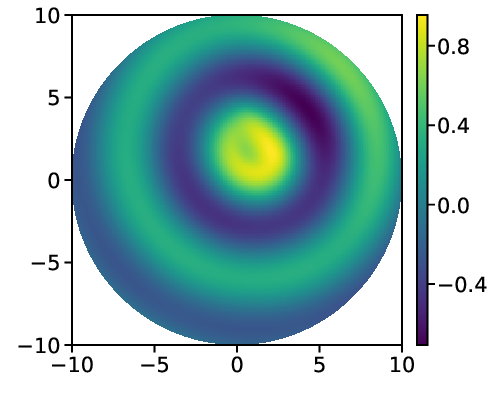}
    \caption{}
    \label{fig2_a}
\end{subfigure}\hfill%
\begin{subfigure}[b]{0.33\linewidth}
    \centering
    \includegraphics[width=\linewidth]{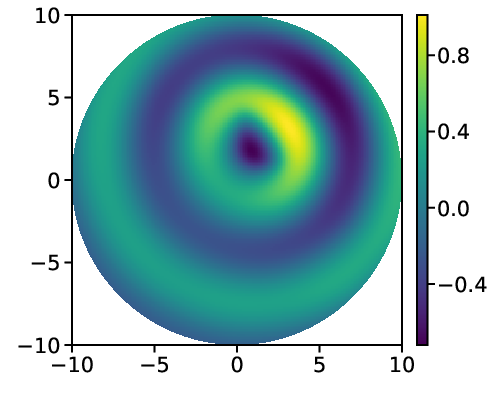}
    \caption{}
    \label{fig2_b}
\end{subfigure}\hfill%
\begin{subfigure}[b]{0.33\linewidth}
    \centering
    \includegraphics[width=\linewidth]{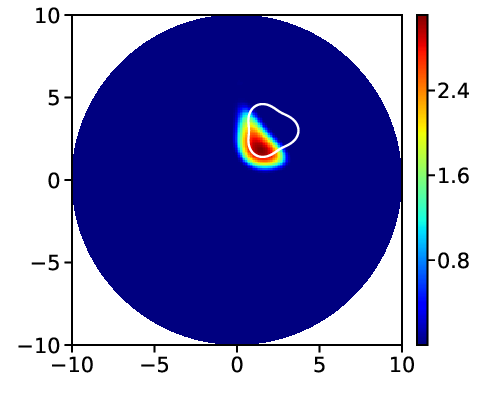}
    \caption{}
    \label{fig2_c}
\end{subfigure}
\par\vspace{-3mm}
\begin{subfigure}[b]{0.33\linewidth}
    \centering
    \includegraphics[width=\linewidth]{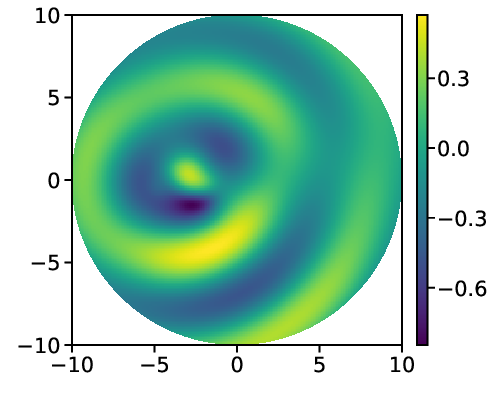}
    \caption{}
    \label{fig2_d}
\end{subfigure}\hfill%
\begin{subfigure}[b]{0.33\linewidth}
    \centering
    \includegraphics[width=\linewidth]{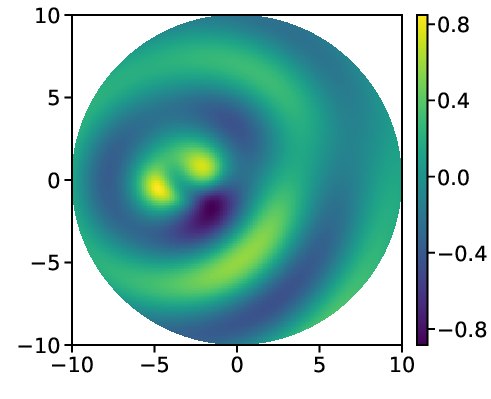}
    \caption{}
    \label{fig2_e}
\end{subfigure}\hfill%
\begin{subfigure}[b]{0.33\linewidth}
    \centering
    \includegraphics[width=\linewidth]{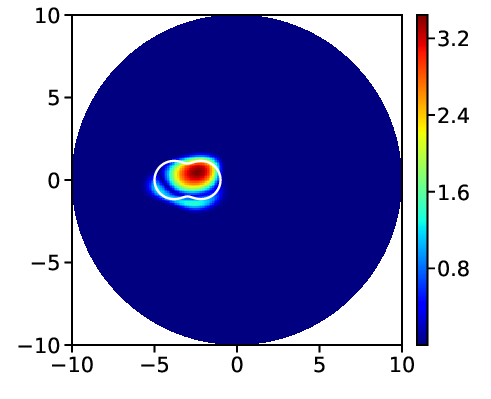}
    \caption{}
    \label{fig2_f}
\end{subfigure}
\par\vspace{-3mm}
\begin{subfigure}[b]{0.33\linewidth}
    \centering
    \includegraphics[width=\linewidth]{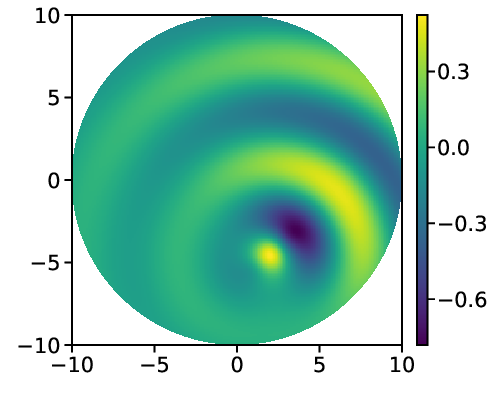}
    \caption{}
    \label{fig2_g}
\end{subfigure}\hfill%
\begin{subfigure}[b]{0.33\linewidth}
    \centering
    \includegraphics[width=\linewidth]{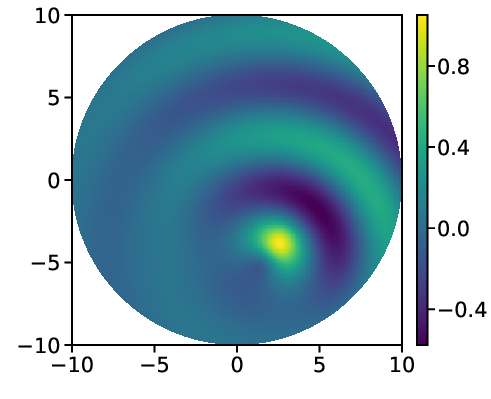}
    \caption{}
    \label{fig2_h}
\end{subfigure}\hfill%
\begin{subfigure}[b]{0.33\linewidth}
    \centering
    \includegraphics[width=\linewidth]{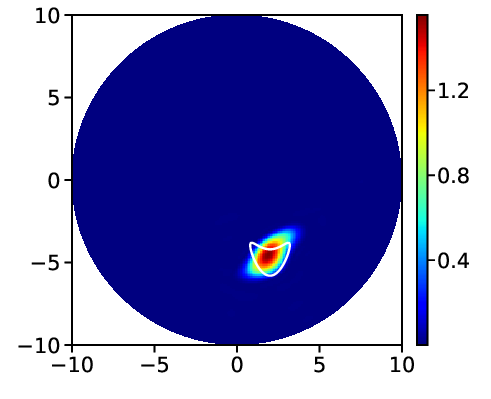}
    \caption{}
    \label{fig2_i}
\end{subfigure}
\par\vspace{-3mm}
\caption{Reconstruction results for individual obstacles. Panels (a)--(c), (d)--(f), and (g)--(i) correspond to the sound-soft triangle, sound-hard peanut, and impedance kite, respectively. From left to right, the columns display $\mathrm{Re}\,u^s(x)$, $\mathrm{Im}\,u^s(x)$, and $|n(x)-1|$. The white solid curves indicate the true obstacle boundaries.}
\label{fig2}
\end{figure}

\begin{figure}[htbp]
\centering
\begin{subfigure}[b]{0.33\linewidth}
    \centering
    \includegraphics[width=\linewidth]{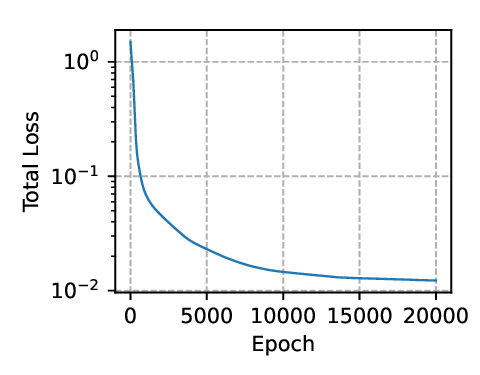}
    \caption{}
    \label{fig3a}
\end{subfigure}\hfill%
\begin{subfigure}[b]{0.33\linewidth}
    \centering
    \includegraphics[width=\linewidth]{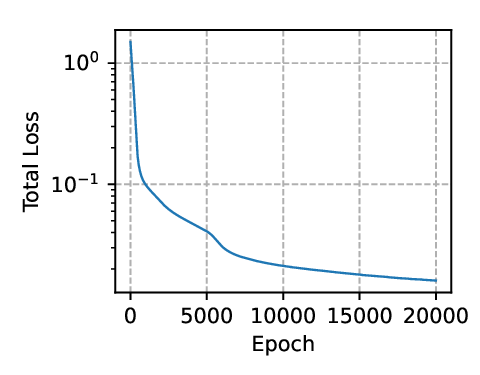}
    \caption{}
    \label{fig3b}
\end{subfigure}\hfill%
\begin{subfigure}[b]{0.33\linewidth}
    \centering
    \includegraphics[width=\linewidth]{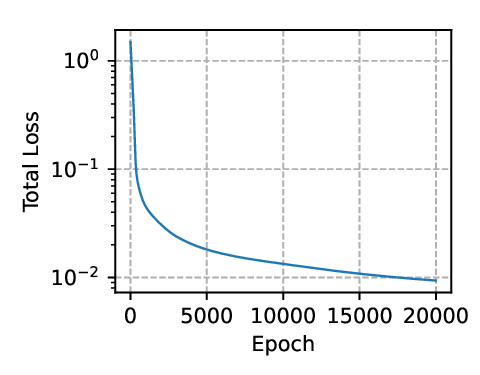}
    \caption{}
    \label{fig3c}
\end{subfigure}
\par\vspace{-3mm}
\caption{Training loss curves for single-obstacle configurations: (a) sound-soft triangle; (b) sound-hard peanut; (c) impedance kite.}
\label{fig2_loss}
\end{figure}

Figure~\ref{fig2} shows the reconstruction results for these three cases in the computational domain $\Omega$. The rows correspond to the triangle, peanut, and kite, respectively, while the columns display the real and imaginary parts of the reconstructed scattered field and the magnitude of the recovered equivalent-medium contrast, $|n(x)-1|$. The contrast magnitude serves as an indicator of obstacle locations, with the white solid curves representing the true obstacle boundaries. Figure~\ref{fig2_loss} shows the training loss curves. The final total loss values are $1.22\times10^{-2}$, $1.60\times10^{-2}$, and $9.36\times10^{-3}$ for the triangle, peanut, and kite, respectively.

\textbf{Example 2: Reconstruction of two obstacles.}
In this example, we evaluate the proposed equivalent-medium approach for localizing two disjoint obstacles with different boundary conditions. Three configurations with different combinations of shapes and boundary conditions are considered: (i) a peanut-shaped sound-soft obstacle and a triangle-shaped sound-hard obstacle, translated by $\mathbf{c}_1=(-3,-3)$ and $\mathbf{c}_2=(3,4)$, respectively; (ii) a peanut-shaped sound-soft obstacle and a kite-shaped impedance obstacle, translated by $\mathbf{c}_1=(-3,-3)$ and $\mathbf{c}_2=(-3,4)$, respectively; and (iii) a kite-shaped sound-hard obstacle and a triangle-shaped impedance obstacle, translated by $\mathbf{c}_1=(-3,3)$ and $\mathbf{c}_2=(0,-2)$, respectively.

\begin{figure}[htbp]
\centering
\begin{subfigure}[b]{0.33\linewidth}
    \centering
    \includegraphics[width=\linewidth]{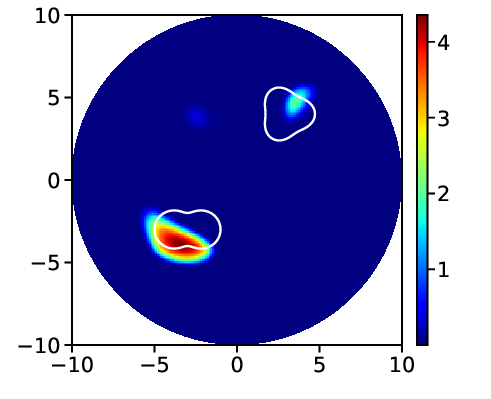}
    \caption{}
    \label{fig3_a}
\end{subfigure}\hfill%
\begin{subfigure}[b]{0.33\linewidth}
    \centering
    \includegraphics[width=\linewidth]{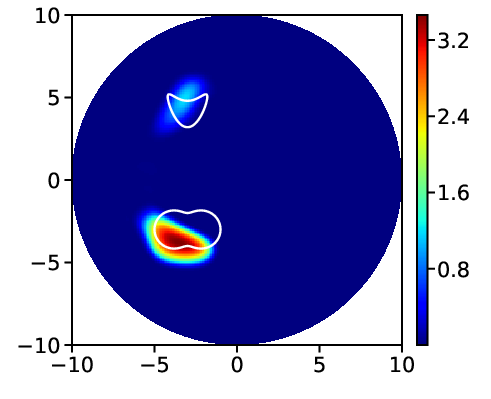}
    \caption{}
    \label{fig3_b}
\end{subfigure}\hfill%
\begin{subfigure}[b]{0.33\linewidth}
    \centering
    \includegraphics[width=\linewidth]{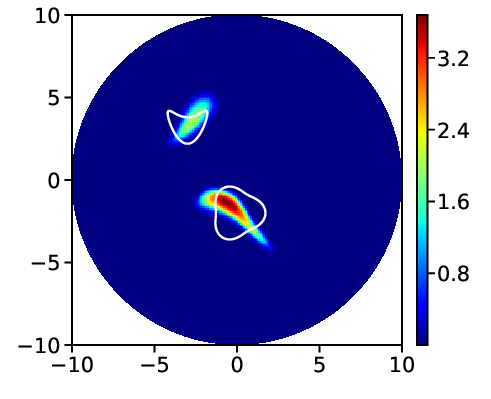}
    \caption{}
    \label{fig3_c}
\end{subfigure}
\par\vspace{-3mm}
\caption{Reconstruction results for two disjoint obstacles. The panels display the recovered equivalent-medium contrast magnitudes $|n(x)-1|$ for three configurations: (a) a sound-soft triangle and a sound-hard peanut; (b) a sound-soft triangle and an impedance kite; and (c) a sound-hard peanut and an impedance kite.}
\label{fig3}
\end{figure}

Figure~\ref{fig3} presents the recovered equivalent-medium contrast magnitudes $|n(x)-1|$ for the three configurations. The final total loss values are $2.89\times10^{-2}$, $2.70\times10^{-2}$, and $2.89\times10^{-2}$ for configurations (i), (ii), and (iii), respectively. In all three cases, the reconstructed contrast magnitude exhibits two distinct high-contrast regions near the true obstacle locations. These results demonstrate the capability of the proposed approach to localize two disjoint obstacles with different boundary conditions.

\textbf{Example 3: Reconstruction of three obstacles.} We next evaluate the proposed equivalent-medium approach for localizing three disjoint obstacles: a triangle, a peanut, and a kite. The obstacles are translated by $\mathbf{c}_1=(3,4)$, $\mathbf{c}_2=(1,-5)$, and $\mathbf{c}_3=(-4,0)$, respectively. Three boundary-condition configurations are considered: (i) Dirichlet boundary conditions on all three obstacles; (ii) Dirichlet boundary conditions on the triangle and peanut and an impedance boundary condition on the kite; and (iii) Dirichlet, Neumann, and impedance boundary conditions on the triangle, peanut, and kite, respectively.

\begin{figure}[htbp]
\centering
\begin{subfigure}[b]{0.33\linewidth}
    \centering
    \includegraphics[width=\linewidth]{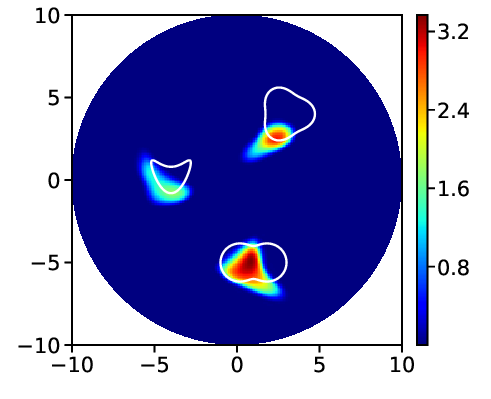}
    \caption{}
    \label{fig4_a}
\end{subfigure}\hfill%
\begin{subfigure}[b]{0.33\linewidth}
    \centering
    \includegraphics[width=\linewidth]{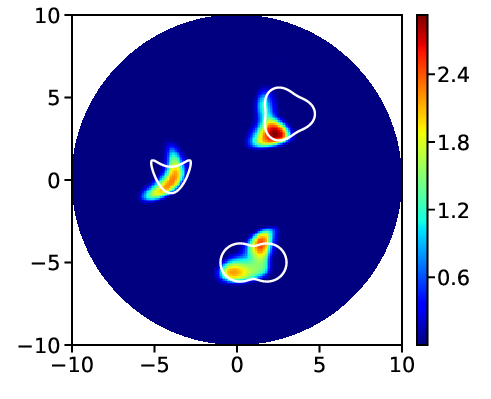}
    \caption{}
    \label{fig4_b}
\end{subfigure}\hfill%
\begin{subfigure}[b]{0.33\linewidth}
    \centering
    \includegraphics[width=\linewidth]{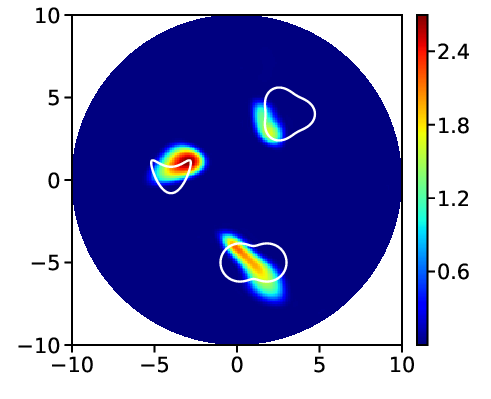}
    \caption{}
    \label{fig4_c}
\end{subfigure}
\par\vspace{-3mm}
\caption{Reconstruction results for three disjoint obstacles. The panels display the recovered equivalent-medium contrast magnitudes $|n(x)-1|$ for three boundary-condition configurations: (a) all three obstacles are sound-soft; (b) the triangle and peanut are sound-soft, while the kite is an impedance obstacle; and (c) the triangle, peanut, and kite are sound-soft, sound-hard, and impedance obstacles, respectively.}
\label{fig4}
\end{figure}

Figure~\ref{fig4} presents the recovered equivalent-medium contrast magnitude $|n(x)-1|$ for each configuration. The final total loss values are $5.10\times10^{-2}$, $5.84\times10^{-2}$, and $5.96\times10^{-2}$ for configurations (i), (ii), and (iii), respectively. In all three cases, the reconstructed contrast magnitude exhibits three distinct high-contrast regions near the true obstacle locations.

\textbf{Example 4: Reconstruction at a higher frequency.}
In this example, we investigate the performance of the proposed equivalent-medium approach at a higher frequency $k=8$. We consider the three disjoint obstacles from Example~3, with Dirichlet boundary conditions imposed on all three obstacles. At this higher wavenumber, the wavefield exhibits more rapid spatial oscillations. Accordingly, the far-field pattern is sampled at $M=400$ uniformly distributed observation directions, and we increase the Fourier feature scale parameter $\sigma_u$ to better capture these oscillatory features.

FieldNet and MediumNet use the Fourier feature mappings defined in \eqref{eq:fourier_feature}, with $\sigma_u=6$, $\sigma_n=1$ and $(P_u,P_n)=(128,64)$. The regularization weight is set to $\lambda_{\mathrm{Reg}}=0.5$. All other settings remain unchanged.

\begin{figure}[htbp]
\centering
\begin{subfigure}[b]{0.33\linewidth}
    \centering
    \includegraphics[width=\linewidth]{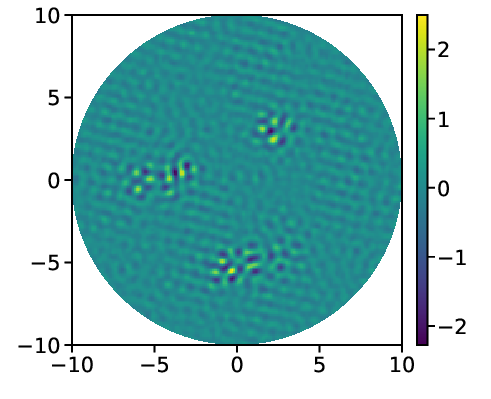}
    \caption{}
    \label{fig5_a}
\end{subfigure}\hfill%
\begin{subfigure}[b]{0.33\linewidth}
    \centering
    \includegraphics[width=\linewidth]{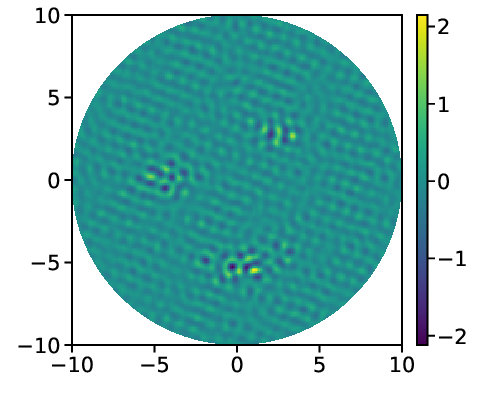}
    \caption{}
    \label{fig5_b}
\end{subfigure}\hfill%
\begin{subfigure}[b]{0.33\linewidth}
    \centering
    \includegraphics[width=\linewidth]{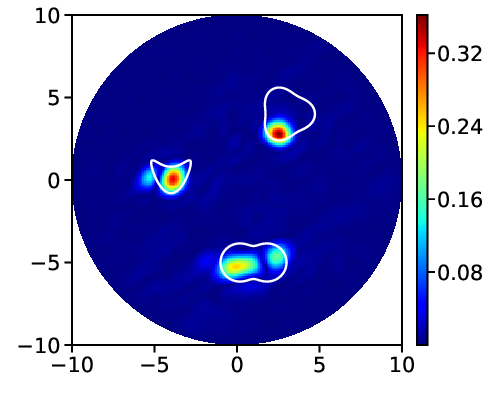}
    \caption{}
    \label{fig5_c}
\end{subfigure}
\par\vspace{-3mm}
\caption{Reconstruction results for three disjoint obstacles at $k=8$, with Dirichlet boundary conditions imposed on all three obstacles. Panels (a), (b), and (c) display $\mathrm{Re}\,u^s(x)$, $\mathrm{Im}\,u^s(x)$, and $|n(x)-1|$, respectively.}
\label{fig5}
\end{figure}

Figure~\ref{fig5} presents the real and imaginary parts of the reconstructed scattered field, together with the magnitude of the recovered equivalent-medium contrast, $|n(x)-1|$.

\textbf{Example 5: Reconstruction from limited-aperture data.} In this example, we investigate the obstacle localization performance of the proposed equivalent-medium approach using limited-aperture far-field data. The classical orthogonality sampling method (OSM)~\cite{potthast2010study} is included for comparison. For each aperture configuration, the OSM indicator is computed directly from the available far-field measurements.

We consider the three disjoint obstacles from Example~3, with Dirichlet boundary conditions imposed on all three obstacles. Three observation configurations are considered: full aperture ($0$--$2\pi$, $M=60$), half aperture ($0$--$\pi$, $M=30$), and quarter aperture ($0$--$\pi/2$, $M=15$). The observation directions are uniformly distributed over each aperture. For each configuration, both methods use the same noisy far-field data corresponding to a single incident wave.

Let $\Gamma_{\mathrm{obs}}\subseteq\mathbb{S}$ denote the observation aperture. Given the measured far-field data $\{u^\infty(\hat{x}_m)\}_{m=1}^{M}$, the OSM indicator is defined by
\[
I(z)
=
\left|
\int_{\Gamma_{\mathrm{obs}}}
e^{ik\hat{x}\cdot z}
u^\infty(\hat{x})\,\mathrm{d}s(\hat{x})
\right|
\approx
\left|
w\sum_{m=1}^{M}
e^{ik\hat{x}_m\cdot z}
u^\infty(\hat{x}_m)
\right|,
\qquad z\in\Omega,
\]
where $w=2\pi/M$ for full-aperture data and $w=\theta/(M-1)$ for limited-aperture data, with $\theta$ denoting the angular width of the observation aperture. High values of $I(z)$ are used to indicate potential obstacle locations. The indicator is evaluated on a uniform Cartesian grid with spacing $0.05$ over $[-10,10]^2$. For visualization, the values inside $\Omega$ are retained and normalized by their maximum.

\begin{figure}[htbp]
\centering
\begin{subfigure}[b]{0.33\linewidth}
    \centering
    \includegraphics[width=\linewidth]{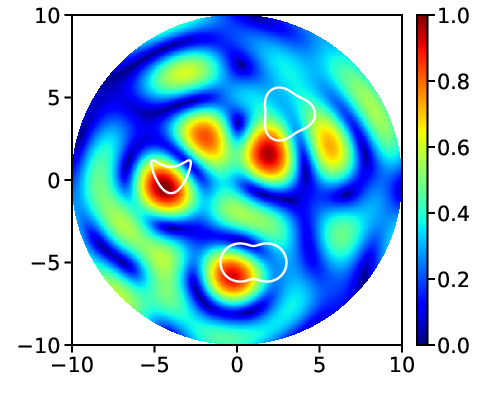}
    \caption{}
    \label{fig6_a}
\end{subfigure}\hfill%
\begin{subfigure}[b]{0.33\linewidth}
    \centering
    \includegraphics[width=\linewidth]{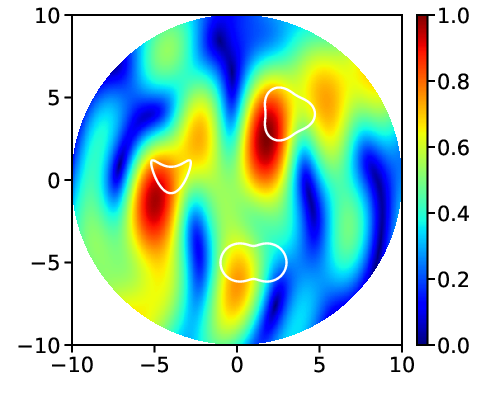}
    \caption{}
    \label{fig6_b}
\end{subfigure}\hfill%
\begin{subfigure}[b]{0.33\linewidth}
    \centering
    \includegraphics[width=\linewidth]{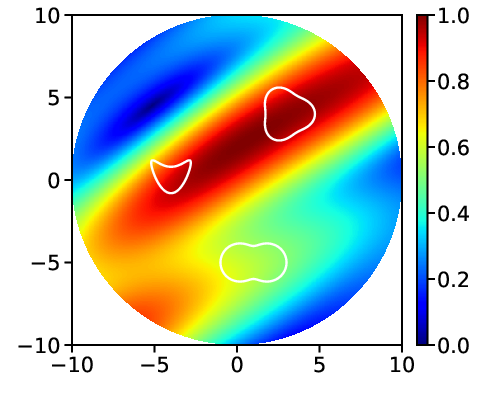}
    \caption{}
    \label{fig6_c}
\end{subfigure}
\par\vspace{-3mm}
\caption{Normalized OSM indicators for three disjoint sound-soft obstacles. Panels (a), (b), and (c) correspond to full-aperture ($0$--$2\pi$), half-aperture ($0$--$\pi$), and quarter-aperture ($0$--$\pi/2$) measurements, respectively.}
\label{fig6}
\end{figure}

\begin{figure}[htbp]
\centering
\begin{subfigure}[b]{0.33\linewidth}
    \centering
    \includegraphics[width=\linewidth]{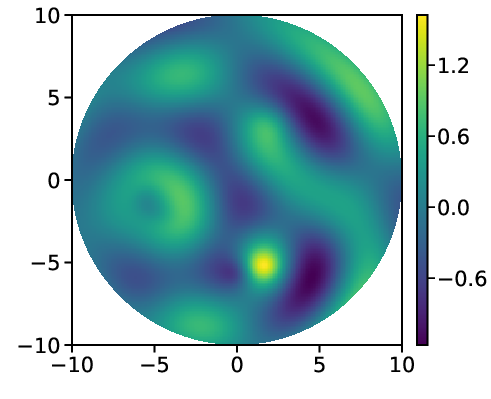}
    \caption{}
    \label{fig7_a}
\end{subfigure}\hfill%
\begin{subfigure}[b]{0.33\linewidth}
    \centering
    \includegraphics[width=\linewidth]{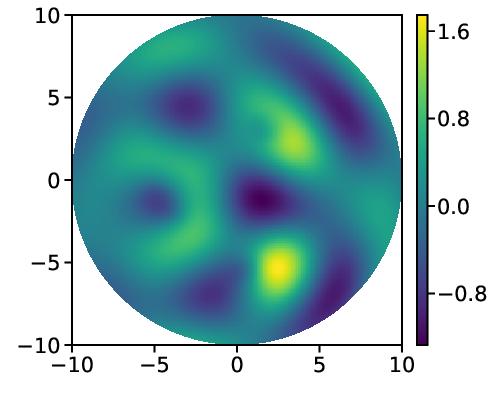}
    \caption{}
    \label{fig7_b}
\end{subfigure}\hfill%
\begin{subfigure}[b]{0.33\linewidth}
    \centering
    \includegraphics[width=\linewidth]{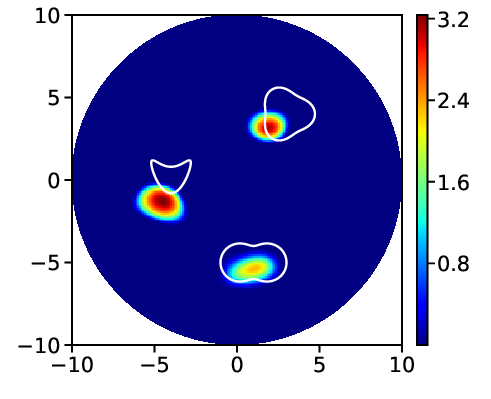}
    \caption{}
    \label{fig7_c}
\end{subfigure}
\par\vspace{-3mm}
\begin{subfigure}[b]{0.33\linewidth}
    \centering
    \includegraphics[width=\linewidth]{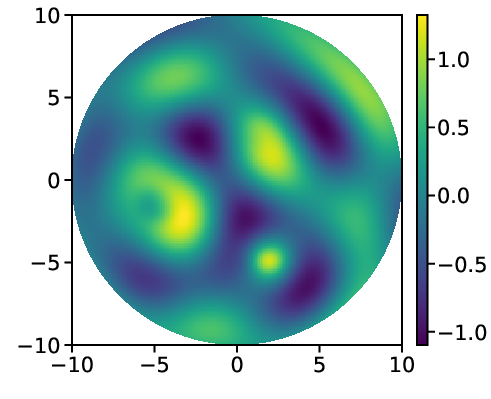}
    \caption{}
    \label{fig7_d}
\end{subfigure}\hfill%
\begin{subfigure}[b]{0.33\linewidth}
    \centering
    \includegraphics[width=\linewidth]{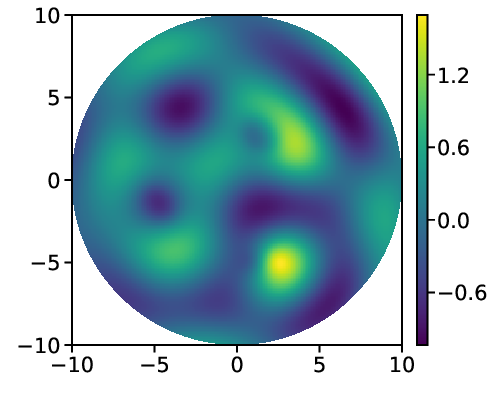}
    \caption{}
    \label{fig7_e}
\end{subfigure}\hfill%
\begin{subfigure}[b]{0.33\linewidth}
    \centering
    \includegraphics[width=\linewidth]{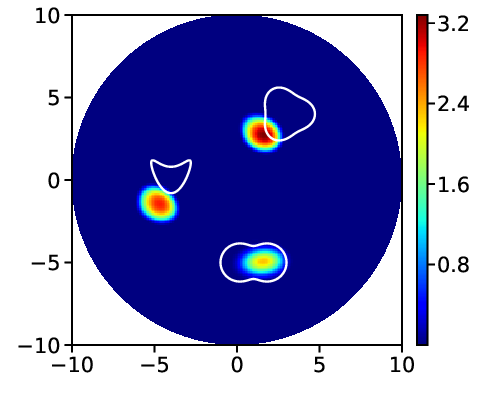}
    \caption{}
    \label{fig7_f}
\end{subfigure}
\par\vspace{-3mm}
\caption{Reconstruction results for three disjoint sound-soft obstacles from limited-aperture far-field data. Panels (a)--(c) and (d)--(f) correspond to half-aperture ($0$--$\pi$) and quarter-aperture ($0$--$\pi/2$) measurements, respectively. From left to right, the columns display $\mathrm{Re}\,u^s(x)$, $\mathrm{Im}\,u^s(x)$, and the recovered equivalent-medium contrast magnitude $|n(x)-1|$.}
\label{fig7}
\end{figure}

Figure~\ref{fig6} presents the normalized OSM indicators for the three observation apertures. The full-aperture equivalent-medium reconstruction for the same obstacle configuration is shown in Figure~\ref{fig4}(\subref{fig4_a}), while Figure~\ref{fig7} presents the corresponding equivalent-medium reconstructions from half- and quarter-aperture data. For the configurations considered, resolving the three obstacles individually using the OSM indicator remains challenging in the full-aperture case, and the localization patterns become less distinct as the observation aperture is reduced. In contrast, the proposed equivalent-medium approach produces three distinguishable high-contrast regions corresponding to the obstacle locations, even with half- and quarter-aperture far-field data.

\section{Conclusions}\label{sec6}

In this paper, we have developed an equivalent-medium approach that reformulates inverse obstacle scattering as an inverse medium problem on a fixed computational domain using far-field data from a single incident wave. We establish the existence of equivalent media whose contrasts are supported within the union of the obstacles and derive geometric constraints on the filled-in supports of equivalent contrasts. In particular, under suitable assumptions, the filled-in support of an equivalent contrast must intersect the closure of each individual obstacle. These results provide a theoretical basis for using the recovered equivalent contrast to extract geometric information about the obstacles.

For numerical implementation, we have developed a Fourier-feature-enhanced physics-informed neural network (PINN) to jointly reconstruct the scattered field and equivalent refractive index. The loss function incorporates the governing equation, a Dirichlet-to-Neumann boundary condition, far-field data consistency, and sparsity regularization. The proposed implementation avoids explicit boundary parameterization and does not require prior knowledge of the number or boundary conditions of the obstacles.

Numerical experiments demonstrate the effectiveness of the proposed approach in localizing single and multiple disjoint obstacles and obtaining preliminary shape information under Dirichlet, Neumann, and impedance boundary conditions, including mixed configurations. Promising results are also obtained at higher frequencies and with limited-aperture far-field data, even for observation apertures as small as $\pi/2$.

Future work will focus on extending the proposed equivalent-medium approach to other inverse scattering problems and exploring alternative numerical implementations. Another direction is to combine the initial geometric information of multiple obstacles obtained from the proposed approach with additional prior information to improve boundary reconstruction through iterative methods.

\section*{Acknowledgments}
The authors would like to thank Professor Jiguang Sun for his helpful discussions.

\section*{Data and Code Availability}
The data and source code used in this study will be made publicly available upon acceptance of the manuscript at the \href{https://github.com/Wangsiya2025/Equivalent-Medium-PINN}{GitHub repository}. The source code has been provided as supplementary material for peer review.

\section*{Declarations}
The authors used ChatGPT (OpenAI) solely for language editing and assistance with numerical code implementation. The theoretical framework, algorithmic design, and scientific interpretations were developed independently by the authors. All AI-assisted text and code were carefully reviewed and verified by the authors, and the code was tested to ensure its correctness. The authors assume responsibility for all content.

\bibliographystyle{elsarticle-num}
\bibliography{refs}

\end{document}